\documentclass[11pt,a4paper]{article}
\usepackage[T1]{fontenc}
\usepackage{lmodern}
\usepackage[margin=27mm]{geometry}
\usepackage{amsmath,amssymb,amsthm,mathtools}
\usepackage{enumitem,booktabs,microtype}
\usepackage{fancyhdr}
\usepackage{xcolor}
\usepackage{tikz}
\usetikzlibrary{shapes.geometric,decorations.pathreplacing}
\usepackage{subcaption}
\usepackage[hidelinks]{hyperref}
\usepackage{xcolor}
\usepackage[hidelinks]{hyperref}
\hypersetup{pdftitle={Cliques in graphs with almost all edges in long cycles}}
\setlist[enumerate]{itemsep=3pt,topsep=5pt}
\newtheorem{theorem}{Theorem}[section]
\newtheorem{observation}{Observation}[section]
\newtheorem{lemma}[theorem]{Lemma}
\newtheorem{corollary}[theorem]{Corollary}
\newtheorem{claim}[theorem]{Claim}

\theoremstyle{remark}
\newtheorem{remark}[theorem]{Remark}
\numberwithin{equation}{section}
\title{Cliques in graphs with almost all edges in long cycles}
\author{
Xin Cheng$^{1,}$\footnote{Email: xincheng@mail.nwpu.edu.cn.}, \; Ervin Gy\H{o}ri$^{2}$\footnote{Email: gyori.ervin@renyi.hu.}, \; Xiaowen Zhang$^{3,}$\footnote{Corresponding author. Email: xiaowzhang0128@126.com}\\
\small $^1$ School of Mathematics and Statistics, Northwestern Polytechnical University \\
\small and Xi'an-Budapest Joint Research Center for Combinatorics, \\
\small Xi'an 710129, Shaanxi, P.R. China.\\
\small $^2$ Alfr\'{e}d R\'{e}nyi Institute of Mathematics, 1053 Budapest, Hungary.\\
\small $^3$ School of Mathematical Sciences, East China
Normal University \\
\small and Shanghai Key Laboratory of Pure Mathematics and Mathematical Practice, \\
\small Shanghai, 200241, Chnia.
}
\date{}
\begin{document}
\maketitle
\thispagestyle{plain}
\begin{abstract}
For a graph $G$ and an edge $e\in E(G)$, let $c_e(G)$ be the length of a longest
cycle containing $e$, and let $N_s(G)$ be the number of copies of $K_s$ in
$G$. Ji and Chen determined the maximum
number of edges in a $2$-connected graph of order $n$ having at least
two edges $e$ with $c_e(G)<k$. In this paper, we extend their result
from edges to cliques. For all integers $n\ge k\ge 6$ and $s\ge 2$, we
determine the maximum of $N_s(G)$ over all $2$-connected graphs $G$
of order $n$ with at least two edges $e$ satisfying $c_e(G)<k$. The maximum is attained by one of three explicit constructions. 
\end{abstract}


\section{Introduction}\label{sec:statement}

All graphs considered are finite, simple and undirected. For a graph $G$,
let $V(G)$ and $E(G)$ denote its vertex set and edge set, respectively,
and let $e(G)=|E(G)|$. The order of $G$ is $|V(G)|$.
For $s\ge2$, let $N_s(G)$ denote the number of copies of $K_s$ in $G$;
in particular, $N_2(G)=e(G)$. The circumference $c(G)$ is the length of a
longest cycle, where length means the number of edges. For $e\in E(G)$,
let $c_e(G)$ be the length of a longest cycle containing $e$, with
$c_e(G)=0$ if there is no such cycle. For an integer $k$, define
\[
 F_G(k)=\{e\in E(G):c_e(G)\le k-1\},
\]
and call its members \emph{bad edges}.

Edge number conditions forcing long cycles have been studied since the
classical theorem of Erd\H{o}s and Gallai~\cite{ErdosGallai1959}, which
states that every $n$-vertex graph with $n\ge k\ge3$ and more than
$\frac{1}{2}(k-1)(n-1)$ edges contains a cycle of length at least $k$.
For $s \geq 2$, define $f_s(n, k, a) = \binom{k-a}{s} + (n-k+a) \binom{a}{s-1}$.
For $2$-connected graphs, Kopylov~\cite{Kopylov1977} determined 
that if $n\ge k\ge5$, $t=\lfloor (k-1)/2\rfloor$, and $G$ has no cycle of length at least $k$, then
\[
 e(G)\le \max
 \left\{f_2(n, k, 2), f_2(n, k ,t)\right\},
\]
with equality only for $H_{n,k,2}$ and $H_{n,k,t}$, where $H_{n,k,a}=K_a\vee(K_{k-2a}\cup I_{n-k+a})$.
Luo~\cite{Luo2018}
extended Kopylov's theorem from edges to cliques and showed 
\[
 N_s(G)\le \max
 \left\{f_s(n, k, 2), f_s(n, k ,t)\right\},
\]
and the same two constructions attain the bound for every fixed $s$. 

Another result of Erd\H{o}s and Gallai in \cite{ErdosGallai1959} showed that a graph without a path of length at least $k$ has $e(G) \leq n(k-1)/2$.
This result was improved by Fan \cite{Fan1990} for $2$-connected graphs which is sharp when $n-2$ is divisible by $k-2$.
Fan's result was generalized by Wang and Lv~\cite{WangLv2008} for all $n \geq 3$.
We restate results of Fan \cite{Fan1990} and Wang an Lv \cite{WangLv2008} as follows.
If $G$ is $2$-connected,
$n\ge k\ge4$, and some edge $e$ lies on no cycle of length at least $k$,
then, 
\[
 e(G)\le q\binom{k-3}{2}+\binom{r}{2}+2(n-2)+1,
\]
where $n-2=q(k-3)+r$ with $0\le r\le k-4$.
This bound is attained by $X_{n,k}=K_2\vee(qK_{k-3}\cup K_r)$.
Ji and Ye~\cite{JiYe2023} proved the following clique extension.

\begin{theorem}[Ji and Ye~\cite{JiYe2023}]\label{thm:one-bad}
Let $n\ge3$, $k\ge4$ and $s\ge3$ be integers. If $G$ is a
$2$-connected graph of order $n$ and $c_e(G)\le k-1$ for some
$e\in E(G)$, then
\[
 N_s(G)\le q\binom{k-1}{s}+\binom{r+2}{s},
\]
where $n-2=q(k-3)+r$ and $0\le r<k-3$.
\end{theorem}

The bound is sharp. The equality structures for the prescribed-edge
problem were subsequently studied by Hu and Zhang~\cite{HuZhang2027}.

\begin{figure}[ht]
\centering
\tikzset{
  vtx/.style={circle,fill=black,inner sep=0pt,minimum size=4pt},
  part/.style={ellipse,draw,thick,fill=white,inner sep=0pt},
  band/.style={fill=black!12,draw=none},
}
\begin{subfigure}[b]{\textwidth}
\centering
\begin{tikzpicture}
  \foreach \x/\w in {-2.5/0.85,1.2/0.85,3.6/0.65}
    \fill[band] (-0.45,2.6) -- (\x-\w,0) -- (\x+\w,0) -- (0.45,2.6) -- cycle;
  \draw[thick] (-0.45,2.6) node[vtx,label={[font=\small]above:$u$}]{}
            -- (0.45,2.6) node[vtx,label={[font=\small]above:$v$}]{};
  \node[vtx,label={[font=\small]below:$w$}] (w) at (-4.6,0) {};
  \draw (-0.45,2.6) -- (w) -- (0.45,2.6);
  \node[part,minimum width=1.7cm,minimum height=1.0cm] at (-2.5,0) {$K_{k-4}$};
  \node at (-0.65,0) {$\cdots$};
  \node[part,minimum width=1.7cm,minimum height=1.0cm] at (1.2,0) {$K_{k-4}$};
  \node[part,minimum width=1.3cm,minimum height=0.8cm] at (3.6,0) {$K_r$};
  \draw[decorate,decoration={brace,mirror,amplitude=5pt}]
    (-3.35,-0.7) -- node[below=5pt,font=\small]{$q$ copies} (2.05,-0.7);
\end{tikzpicture}
\caption{$G_1=K_2\vee(K_1\cup qK_{k-4}\cup K_r)$}
\end{subfigure}

\vspace{4mm}
\begin{subfigure}[b]{\textwidth}
\centering
\begin{tikzpicture}
  \coordinate (A) at (0,0);
  \coordinate (L) at (-3.2,0);
  \coordinate (I) at (3.2,0);
  \fill[band] (-3.2,0.75) -- (0,0.6) -- (0,-0.6) -- (-3.2,-0.75) -- cycle;
  \fill[band] (3.2,1.25) -- (0,0.6) -- (0,-0.6) -- (3.2,-1.25) -- cycle;
  \node[part,minimum width=1.4cm,minimum height=1.2cm] at (A) {$K_a$};
  \node[part,minimum width=2.1cm,minimum height=1.5cm] at (L) {$K_{k+1-2a}$};
  \node[part,dashed,minimum width=0.9cm,minimum height=2.6cm] at (I) {};
  \foreach \y in {0.85,0.45,-0.85} \node[vtx] at (3.2,\y) {};
  \node at (3.2,-0.13) {$\vdots$};
  \node[font=\small,right] at (3.7,0) {$I_{n-k-1+a}$};
\end{tikzpicture}
\caption{$H_a=K_a\vee(K_{k+1-2a}\cup I_{n-k-1+a})$}
\end{subfigure}
\captionsetup{justification=centering}
\caption{$G_1$ and $H_a$. A shaded band indicates
that every vertex on one side is adjacent to every vertex on the other side.}
\label{fig:extremal}
\end{figure}
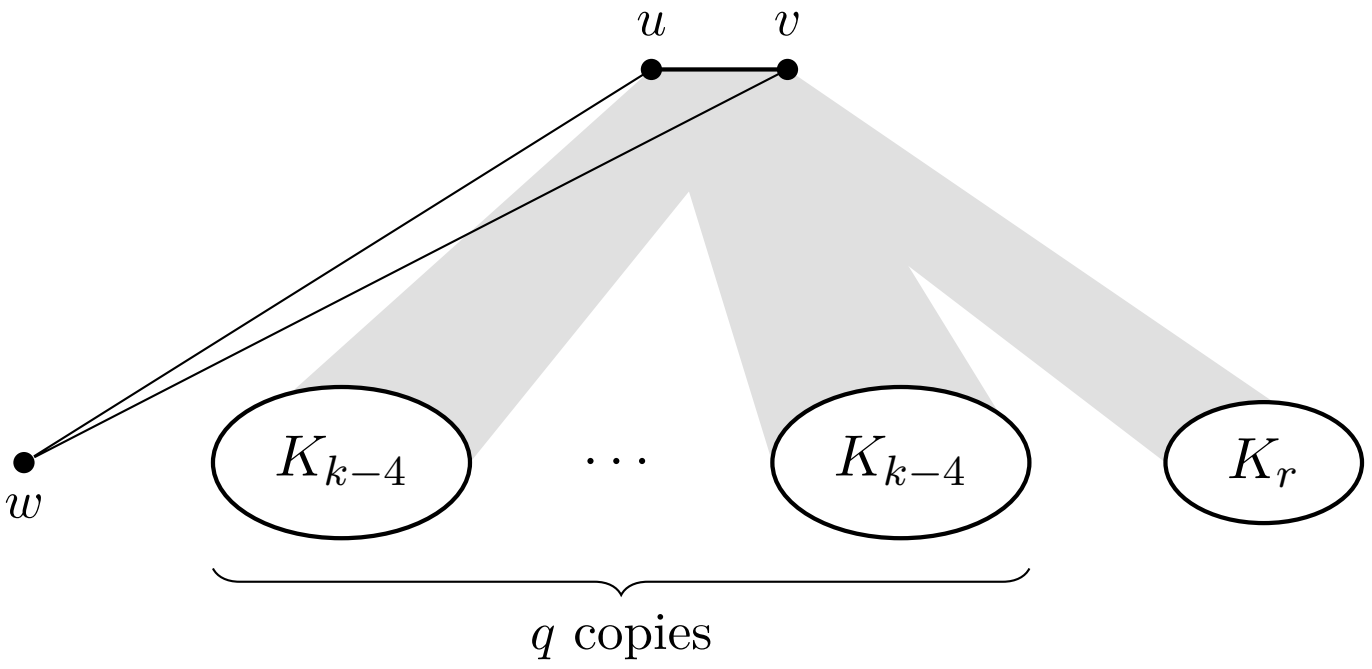
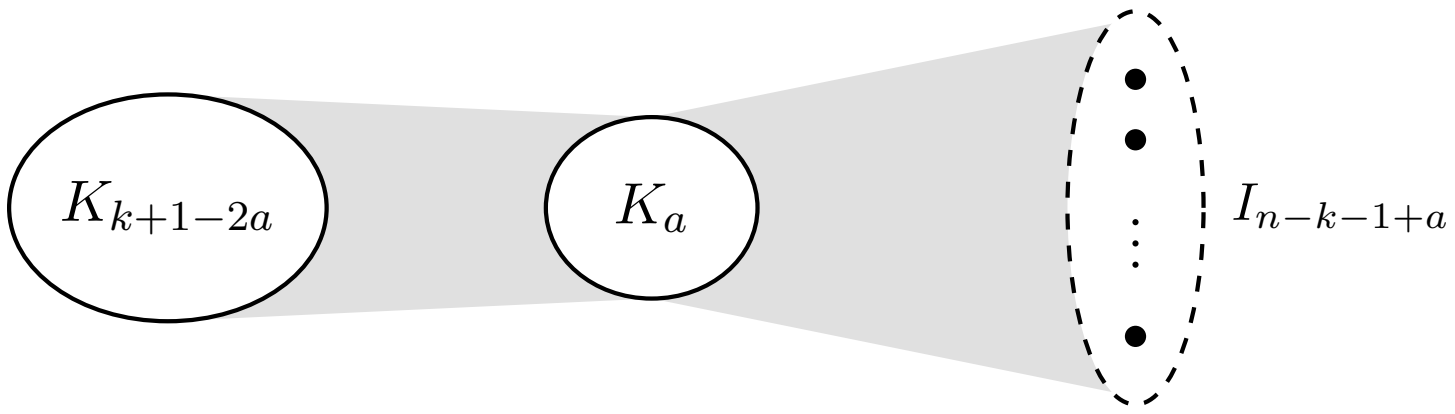

Throughout, we use the convention $\binom{a}{b}=0$ for integers $a\ge0$ and
$b<0$ or $b>a$. Let $n\ge k\ge6$ and $s\ge2$ be integers. Write $n-3=q(k-4)+r$, where $0\le r<k-4$, and $t=\left\lfloor k/2 \right\rfloor$.
Define $G_1=K_2\vee\bigl(K_1\cup qK_{k-4}\cup K_r\bigr)$ and $H_a=K_a\vee\bigl(K_{k+1-2a}\cup I_{n-k-1+a}\bigr)$, where $3\le a\le t$. Let $G_2=H_t$ and $G_3=H_3$. See Figure~\ref{fig:extremal}.  

For $s\ge2$ and $i\in\{1,2,3\}$, let $f_{i,s}(n,k)=N_s(G_i)$. Then, 
\begin{align*}
 f_{1,s}(n,k)&=q\binom{k-2}{s}+\binom{r+2}{s}+\binom{3}{s}-(q+1)\binom{2}{s},\\
 f_{2,s}(n,k)&=\binom{k+1-t}{s}+(n-k-1+t)\binom{t}{s-1},\\
 f_{3,s}(n,k)&=\binom{k-2}{s}+(n-k+2)\binom{3}{s-1},
\end{align*}
Moreover, we define
\begin{equation}\label{eq:def-T}
 f_s(n,k)=\max\bigl\{f_{1,s}(n,k),\,f_{2,s}(n,k),\,f_{3,s}(n,k)\bigr\}.
\end{equation}
Ji and Chen~\cite{JiChen2018} studied the related problem in which
at least two edges do not lie on cycles of length at least $k$.
Their result states that for $n\ge k\ge6$, every $2$-connected $n$-vertex graph with $e(G) > f_2(n,k)$ satisfies $|F_G(k)|\le1$.
Our aim is to determine the corresponding threshold for the number of $s$-cliques.

\begin{theorem}\label{thm:main}
Let $n\ge k\ge6$ and $s\ge2$ be integers. If $G$ is a $2$-connected graph of order $n$ with $|F_G(k)|\ge2$, then $N_s(G)\leq f_s(n,k)$. Moreover, the bound is sharp.
\end{theorem}

For $s=2$, Theorem~\ref{thm:main} is precisely Theorem~1.2
of Ji and Chen~\cite{JiChen2018}. We therefore prove Theorem~\ref{thm:main} for $s\ge3$. We note that which of $G_1,G_2$, or $G_3$ is extremal depending on $s$.

We now verify that the bound in Theorem~\ref{thm:main} is sharp. Since
$N_s(G_i)=f_{i,s}(n,k)$ for $i\in\{1,2,3\}$, it suffices to show that
each $G_i$ is $2$-connected and satisfies $|F_{G_i}(k)|\ge2$.
It is trivial that $G_i$ is $2$-connected for each $i$.

In $G_1$, let $u,v$ be the vertices of $K_2$, and let $w$
be the vertex of the $K_1$; see Figure~\ref{fig:extremal}. Since $N_{G_1}(w)=\{u,v\}$, every cycle through $uw$ also contains $vw$, and the rest of it is a
$(u,v)$-path whose internal vertices lie in a single component of
$G_1-\{u,v\}$. Each such component has at most $k-4$ vertices, so the
cycle has length at most $k-1$. Hence $uw,vw\in F_{G_1}(k)$.

Now let $3\le a\le t$, and let $C$ be a cycle of $H_a$ containing an
edge of $K_a$. Let $p\le a$ be the number of vertices of
$K_a$ on $C$. Deleting these vertices splits $C$ into at most $p-1$
nonempty segments since two of them are consecutive on $C$. Each
segment lies either in $K_{k+1-2a}$ or consists of a single vertex of
$I_{n-k-1+a}$. If $C$ meets $K_{k+1-2a}$, then at most $p-2$
segments consist of vertices of the independent part, and
\[
 |C|\le p+(k+1-2a)+(p-2)=k-1-2(a-p)\le k-1.
\]
Otherwise $|C|\le p+(p-1)\le 2t-1\le k-1$. Thus every edge of $K_a$ belongs to $F_{H_a}(k)$, and $|F_{H_a}(k)|\ge\binom{a}{2}\ge3$. In particular, this holds for
$G_2=H_t$ and $G_3=H_3$.

\medskip
\begin{remark}
In $G_1$, on any cycle through $uv$, the rest of the cycle is a
$(v,u)$-path whose internal vertices lie in a single component of
$G_1-\{u,v\}$, so the cycle has length at most $(k-4)+2=k-2$. Together with $uw$ and $vw$, this gives $|F_{G_1}(k)|\ge3$. Hence
Theorem~\ref{thm:main} remains true, with the same threshold
$f_s(n,k)$, when the condition $|F_G(k)|\ge2$ is replaced by
$|F_G(k)|\ge3$.
\end{remark}

For cliques of order at least five, the first construction always
attains the maximum.

\begin{corollary}\label{cor:high-cliques}
Let $n\ge k\ge6$ and $s\ge5$ be integers, and $n-3=q(k-4)+r$, where $0\le r<k-4$. Then
\[
 \max\{N_s(G):|V(G)|=n,\ G\text{ is $2$-connected},\ |F_G(k)|\ge2\}
 =q\binom{k-2}{s}+\binom{r+2}{s}.
\]
\end{corollary}

The rest of paper is organized as follows.
In Section~\ref{sec:prelim}, we introduce notation and useful lemmas. In Section~\ref{sec:main-proof}, we give the proof of Theorem~\ref{thm:main}.
The proofs of Corollary~\ref{cor:high-cliques} and some technical lemmas are included in Appendix.

\section{Preliminaries and a new lemma}\label{sec:prelim}

Let $G$ be a graph. For $v\in V(G)$, let $N_G(v)$ denote the neighbourhood of $v$ and $N_G[v] = N_G(v) \cup \{v\}$, and let $d_G(v)=|N_G(v)|$. 
For $X\subseteq V(G)$, let $G[X]$ be the subgraph of
$G$ induced by $X$, and let $G-X=G[V(G)\setminus X]$. We write $G-v$
for $G-\{v\}$, and $G-H$ for $G-V(H)$ when $H$ is a subgraph of $G$.
For a nonedge $uv$ of $G$, let $G+uv$ be the graph obtained from $G$
by adding the edge $uv$. For an edge $uv$ of $G$, let $G/uv$ be the
graph obtained from $G$ by contracting $uv$. For a positive integer $m$, let $[m]=\{1,\dots,m\}$.

For vertices $x$ and $y$, an \emph{$(x,y)$-path} is a path with end
vertices $x$ and $y$. For a subgraph $H$ of $G$ and $v\in V(G)$, let
$d_H(v)=|N_G(v)\cap V(H)|$. For a cycle $C$, we write $|C|$ for its
length, which is also its number of vertices. For distinct edges $e,f$
of $G$, let $c_{e,f}(G)$ denote the length of a longest cycle of $G$
containing both $e$ and $f$. A set $\{u,v\}\subseteq V(G)$ is a \emph{two-vertex cut} of $G$ if $G-\{u,v\}$ is disconnected, and it is \emph{adjacent} if $uv\in E(G)$.

The proof of Theorem~\ref{thm:main} is by induction on $n$. When $G$
has an adjacent two-vertex cut, we split $G$ into two parts and bound
the number of cliques in each part separately. For a small part, the
only information available is often its number of edges; the following
clique version of the Kruskal--Katona theorem converts an edge bound
into a clique bound. It is used in Subcases~2.2 and~2.3 of the proof
of Claim~\ref{clm: induction step two-vertex cut adjacent}.

\begin{theorem}\cite{Katona1968,Kruskal1963}
\label{thm:KK}
Let $a\ge1$ and $0\le b\le a$ be integers, and let $G$ be a graph with
at most $\binom{a}{2}+b$ edges. Then
\[
 N_s(G)\le\binom{a}{s}+\binom{b}{s-1}
\]
for every integer $s\ge3$.
\end{theorem}

In the same claim, we need to show that all bad edges lie in one part and estimate the length of cycles through two given edges. The following classical fact
guarantees that the parameter $c_{e,f}(G)$ is well defined in a
$2$-connected graph.

\begin{observation}\label{lem:two-edges-cycle}
    Any two distinct edges of a 2-connected graph lie on a common cycle.
\end{observation}

The following result of Ji and Chen is used in Subcases~2.2 and~2.3 of the proof of
Claim~\ref{clm: induction step two-vertex cut adjacent}.

\begin{theorem}\cite{JiChen2018}
\label{thm:dense-two-edges}
Let $G$ be a $2$-connected graph of order $n\ge5$, and let $e_1,e_2$
be distinct edges of $G$.
\begin{enumerate}
\item[(i)] If $e(G)>\binom{n-1}{2}+3$, then $G$ has a Hamilton cycle
containing both $e_1$ and $e_2$.
\item[(ii)] If $e(G)\ge\binom{n-1}{2}+3$, then $G$ has a cycle of
length at least $n-1$ containing both $e_1$ and $e_2$.
\end{enumerate}
\end{theorem}

We also use two graph operations that do not decrease the number of
$s$-cliques and behave well with respect to $c_e$. The first is edge
contraction.

\begin{lemma}\cite{JiChen2018,JiYe2023}
\label{lem:contraction}
Let $G$ be a $2$-connected graph of order at least four, and let
$uv\in E(G)$.
\begin{enumerate}
\item[(i)] If $G-\{u,v\}$ is connected, then $G/uv$ is
$2$-connected.
\item[(ii)] If $N_G(u)\cap N_G(v)=\varnothing$, then
$N_s(G/uv)\ge N_s(G)$ for every $s\ge3$.
\end{enumerate}
\end{lemma}

The second operation is edge switching. For an edge $uv$ of $G$, an \emph{edge-switching} from $v$ to $u$ is to replace each edge $vx$ by a new edge $ux$ for every $x\in N(v)\setminus N[u]$. The resulting graph is called the \emph{edge-switching graph} of $G$ from $v$ to $u$, denoted by $G[v\rightarrow u]$.

\begin{lemma}\cite{JiChen2018}
\label{lem:switch-connectivity}
Let $G$ be 2-connected, and let $uv\in E(G)$. Assume that
$G-\{u,v\}$ is connected and $N_G(u)\cap N_G(v)\ne\varnothing$.
Then $G[v\to u]$ is 2-connected.
\end{lemma}

\begin{lemma}\cite{JiYe2023}\label{lem:switch-cliques}
Let $G$ be a connected graph, and let $uv\in E(G)$. Then $N_s(G[v\to u])\ge N_s(G)$
for each integer $s\geq 2$.
\end{lemma}

\begin{lemma}\cite{JiChen2018}
\label{lem:switch-cycles}
If $G$ is a connected graph and $uv$ is an edge of $G$, let $G'=G[v\to u]$.  Then:
\begin{enumerate}
\item[(i)] if $ux\in E(G)$, then $c_{ux}(G')\le c_{ux}(G)$;
\item[(ii)] if $vy\in E(G)$ and $y\ne u$, then $uy\in E(G')$ and
$c_{uy}(G')\le c_{vy}(G)$;
\item[(iii)] if $e\in E(G)$ has neither endpoint in $\{u,v\}$, then
$c_e(G')\le c_e(G)$.
\end{enumerate}
\end{lemma}

In the final step of the proof, $G$ has a universal vertex $u$, and we
need to bound $N_s(G-u)+N_{s-1}(G-u)$. For this purpose we prove a
version of Luo's theorem~\cite{Luo2018} in which a single parameter
controls all clique orders simultaneously. As in~\cite{Luo2018}, the
proof relies on the following lemma of Kopylov.

\begin{lemma}\cite{Kopylov1977}\label{thm:kopylov-path}
Let $G$ be a $2$-connected graph, and let $P$ be an $(x,y)$-path in $G$
with $\ell$ edges. Then $G$ has a cycle of length at least
$\min\{\ell+1,\,d_P(x)+d_P(y)\}$.
\end{lemma}

For an integer $\alpha\ge0$, the \emph{$\alpha$-disintegration} of a
graph $G$ is the process of repeatedly deleting a vertex of degree at
most $\alpha$ in the current graph, until the resulting graph has
minimum degree at least $\alpha+1$ or is empty. The resulting graph,
denoted by $H(G,\alpha)$, is called the \emph{$(\alpha+1)$-core} of
$G$. Moreover, $V(H(G,\beta))\subseteq V(H(G,\alpha))$ whenever
$\alpha\le\beta$.

\begin{lemma}\label{lem:simultaneous-kopylov}
Let $n\ge l\ge5$ be integers, and let $G$ be a $2$-connected graph of
order $n$ with no cycle of length at least $l$. Then there is an
integer $a$ with $2\le a\le\lfloor (l-1)/2\rfloor$ such that
\[
 N_j(G)\le\binom{l-a}{j}+(n-l+a)\binom{a}{j-1}
\]
for every integer $j\ge2$.
\end{lemma}
\begin{proof}
    Let $G$ be a $2$-connected graph of order $n$ with no cycle of length at least $l$.
    Since adding edges cannot decrease the number of cliques and preserves $2$-connectivity, we may assume that $G$ is edge-maximal with no cycle of length at least $l$.
    For every nonedge $uv$, the graph $G + uv$ contains a cycle of length at least $l$ using the edge $uv$.

    Let $t = \left\lfloor (l-1)/2 \right\rfloor$.
    Delete vertices with degree at most $t$ in $G$ iteratively and denote the resulting graph $H(G, t)$ by $G_t$.
    If $|V(G_t)| = 0$, consider the first $n - t$ vertices in its deletion order, each deletion remove at most $\binom{t}{j-1}$ copies of $K_j$; for the last $t$ vertices, there are at most $\binom{t}{j}$ copies of $K_j$.
    Hence 
    \begin{equation*}
       N_j(G) \leq (n - t)\binom{t}{j-1} + \binom{t}{j} \leq \binom{l - t}{j} + (n - l + t)\binom{t}{j-1}.
    \end{equation*}
    This finish the case when $|V(G_t)| = 0$.

    Now, assume that $|V(G_t)| \neq 0$. We first show that $G_t$ is complete. Suppose not, among all paths in $G$ whose endvertices are nonadjacent in $G_t$, we choose a longest path and denote it by $P$.
    Since $G$ is edge-maximal, the length of $P$ is at least $l-1$. Let the endvertices of $P$ be $u$ and $v$. Let $w$ be a neighbour of $u$ in $G_t$, and suppose that
$w\notin V(P)$. If $wv\in E(G)$, then $P$ together with $vwu$ forms a
cycle of length at least $l+1$, a contradiction. If $wv\notin E(G)$, then
$wuPv$ is a longer path whose end vertices are nonadjacent vertices of
$G_t$, contrary to the choice of $P$. Hence $N_{G_t}(u)\subseteq V(P)$. Similarly, $N_{G_t}(v)\subseteq V(P)$. By Lemma \ref{thm:kopylov-path}, $G$ has a cycle with length at least 
    \begin{equation*}
        \min \left\{l, 2 \left(\left\lfloor \frac{l-1}{2} \right\rfloor + 1\right)\right\} \geq l,
    \end{equation*}
    a contradiction.

    Since $G_t$ is complete, we have $|V(G_t)| - 1 \geq t + 1$.
    We claim that $|V(G_t)| \leq l - 2$.
    A clique of order at least $l$ contains a cycle of length $l$,
    so we only need to consider the case when $|V(G_t)| = l - 1$.
    Choose a vertex $u \in V(G) \setminus V(G_t)$.
    Since $G$ is $2$-connected, there are two internally disjoint paths connect $u$ and $G_t$.
    These two paths together with a Hamilton path in $G_t$ form a cycle of length at least $l$, a contradiction.

    Let $t' = l - |V(G_t)|$.
    Delete vertices with degree at most $t'$ in $G$ iteratively and denote the resulting graph $H(G,t')$ by $G_{t'}$. Since $t+2\le|V(G_t)|\le l-2$ and $l\le 2t+2$, we have $2\le t' \le t$. Then $G_t \subseteq G_{t'}$.
    We claim that $G_t = G_{t'}$.
    Suppose not, let $z \in V(G_{t'}) \setminus V(G_t)$. Then $z$ has at most $t$ neighbours in $G_t$. Since $|V(G_t)|\ge t+2$, there is a vertex of $G_t$ not adjacent to $z$. Among all paths in $G$ whose endvertices are such a
pair, choose a longest one, say an $(x,y)$-path $P'$ with $m$ edges,
where $x\in V(G_{t'})$, $y\in V(G_t)$ and $xy\notin E(G)$. Since $G$ is
edge-maximal, $m\ge l-1$. 
    
    Let $y'\in V(G_t)$ be a neighbour of $y$, and suppose that
$y'\notin V(P')$. If $xy'\in E(G)$, then $P'$ together with $yy'x$
forms a cycle of length $m+2>l$, a contradiction. If
$xy'\notin E(G)$, then $xP'yy'$ is a longer path whose end vertices
$x\in V(G_{t'})$ and $y'\in V(G_t)$ are nonadjacent, contradiction to the
choice of $P'$. Hence $N_{G_t}(y)\subseteq V(P')$. Similarly, $N_{G_{t'}}(x)\subseteq V(P')$.

Since $G_t$ is complete and $G_{t'}$ has minimum degree at least $t'+1$,
we obtain $d_{P'}(y)\ge|V(G_t)|-1$ and $d_{P'}(x)\ge t'+1$. By Lemma~\ref{thm:kopylov-path}, we have $G$ has a cycle of length at least
\[
\min\bigl\{m+1,\ d_{P'}(x)+d_{P'}(y)\bigr\}
 \ge\min\bigl\{l,\ |V(G_t)|+t'\bigr\}=l,
\]
a contradiction. Hence $G_t=G_{t'}$. 
    
Now we count the number of copies of $K_j$ in $G$.
    For the $n - |V(G_t)|$ deleted vertices, each deletion removes at most $\binom{t'}{j-1}$ copies of $K_j$.
    For the remaining $|V(G_t)|$ vertices, there are $\binom{|V(G_t)|}{j}$ copies of $K_j$.
    Thus
    \begin{equation*}
        N_j(G) \leq (n - |V(G_t)|) \binom{t'}{j-1} + \binom{|V(G_t)|}{j} = \binom{l - t'}{j} + (n - l + t') \binom{t'}{j-1},
    \end{equation*}
    for every $j \geq 2$ with the same choice of $t'$. This completes the proof.
\end{proof}

\begin{corollary}
\label{cor:weighted-luo}
Let $n\ge k\ge6$, $s\ge3$, and let $G$ be a $2$-connected graph of order
$n-1$ with circumference at most $k-2$.
Then
\[
N_s(G)+N_{s-1}(G)\leq \max\bigl\{f_{2,s}(n,k),\,f_{3,s}(n,k)\bigr\}.
\]
\end{corollary}

\begin{proof}
Let $t=\lfloor k/2\rfloor$. By Lemma \ref{lem:simultaneous-kopylov}, there exists an integer $2 \leq a \leq \left\lfloor (k-2)/2 \right\rfloor=t-1$ such that
    \begin{equation*}
        N_j(G) \leq \binom{k-1-a}{j} + (n- k + a) \binom{a}{j-1},
    \end{equation*}
for $j\in \{s-1,s\}$.
    Then
    \begin{equation*}
        N_s(G)+N_{s-1}(G)\leq \binom{k-a}{s} + (n- k+ a) \binom{a+1}{s-1}.
    \end{equation*}
Moreover, the function $f(a) = \binom{k-a}{s} + (n- k+ a) \binom{a+1}{s-1}$ is convex on $a \in [2, t-1]$, since for $2\leq a\leq t-3$ its second difference satisfies
    \begin{equation*}
        \binom{k-a-2}{s-2}
+2\binom{a+1}{s-2}
+(n-k+a+2)\binom{a+1}{s-3}\ge0
    \end{equation*}
    Therefore $f$ attains its maximum on the integer interval $[2,t-1]$ at an endpoint.
    As $f(2) = f_{3, s}(n, k)$ and $f(t-1) = f_{2, s}(n, k)$, the statement follows.
\end{proof}

\section{Proof of Theorem~\ref{thm:main}}\label{sec:main-proof}
In this section, we prove Theorem~\ref{thm:main}. Since
the case $s=2$ is proved by Ji and Chen~\cite{JiChen2018}, we fix $k\ge6$
and $s\ge3$, and proceed by induction on $n\ge k$.

\begin{proof}[\bf Proof of Theorem~\ref{thm:main}]
    We prove this theorem by induction on $n\ge k$.
    For the base case $n = k$, it is sufficient to prove that if $G$ is a $2$-connected graph of order $n$ with at least two edges that do not lie on a Hamilton cycle, then $N_s(G) \leq f_s(n, n)$.

    Let $G$ be a $2$-connected graph of order $n$ with at least two edges $e_1, e_2$ that are not contained in a Hamilton cycle.
    Adding an edge preserves $2$-connectivity and does not decrease
$N_s(G)$. Hence we may assume that $G$ is edge-maximal, i.e., $G + uv$ contains at most one edge that is not contained in a Hamilton cycle for any nonedge $uv$.

    \begin{claim}\label{clm: base case sum of degree of nonedge}
        For any nonedge $uv$ of $G$, we have $d_G(u) + d_G(v) \leq n$.
    \end{claim}
    \begin{proof}[Proof of Claim \ref{clm: base case sum of degree of nonedge}]
        By the edge-maximality of $G$, $G + uv$ contains at most one edge that is not in a Hamilton cycle. Hence one of $e_1,e_2$, say $e_1$, lies on a
Hamilton cycle $C$ of $G+uv$. Thus $C-uv$ is a Hamilton path
$P=v_1v_2\cdots v_n$ of $G$ with $v_1=u$ and $v_n=v$, and
$e_1=v_iv_{i+1}$ for some $i\in[n-1]$. 
        Let $L = \{j \in [n-1]: v_1 v_{j+1} \in E(G)\}$ and $R = \{j \in [n-1]: v_n v_j \in E(G)\}$. Since $uv\notin E(G)$, we have $|L| = d_G(u)$ and $|R| = d_G(v)$.
        If $j \in L \cap R$ and $j \neq i$, then $v_1 v_2 \dots v_j v_n v_{n-1} \dots v_{j+1} v_1$ is a Hamilton cycle containing $e_1$ in $G$, a contradiction.
        Hence $L \cap R \subseteq \{i\}$, and $d_G(u) + d_G(v) \leq n-1 + 1 = n$.
    \end{proof}

    \begin{claim}\label{clm: base case no clique of order n-1}
        There is no clique of order $n-1$ in $G$.
    \end{claim}
    \begin{proof}[Proof of Claim \ref{clm: base case no clique of order n-1}]
Suppose that $Q$ is a clique of size $n-1$ in $G$, and let $u$ be the
remaining vertex. Since $G$ is $2$-connected, there exist at least two neighbors $v_1, v_2$ of $u$ in $Q$.

For any $v \in N_G(u)$, the edge $uv$ is contained in a Hamilton cycle. In fact, choose a vertex $v' \in N_G(u)\setminus \{v\}$. The Hamilton $(v,v')$-path in $G[Q]$ together with $v u v'$ form a Hamilton cycle containing $uv$ in $G$. Moreover, every edge of $E(G[Q])$ other than $v_1v_2$ lies on a Hamilton
$v_1v_2$-path of $G[Q]$, which together with $v_1uv_2$ forms a Hamilton cycle
of $G$. Hence at most one edge of $G$ lies on no
Hamilton cycle, a contradiction.
    \end{proof}

    Let $t = \left\lfloor n/2 \right\rfloor$.
    Delete vertices with degree at most $t$ iteratively from $G$ and denote the resulting graph $H(G,t)$ by $G_t$.
    If $V(G_t) = \emptyset$, consider the first $n - t$ vertices in deletion order, each deletion removes at most $\binom{t}{s-1}$ copies of $K_s$; for the last $t$ vertices, there are at most $\binom{t}{s}$ copies of $K_s$.
    Then we have
    \begin{equation*}
        N_s(G) \leq (n-t) \binom{t}{s-1} + \binom{t}{s}.
    \end{equation*}
    If $n=2t$, this right-hand side equals $\binom{t+1}{s}+(t-1)\binom t{s-1}=f_{2,s}(n,n)$.
    If $n=2t+1$, then $\binom ts+(n-t)\binom t{s-1} \leq \binom ts+(t+1)\binom t{s-1}+\binom t{s-2} = \binom{t+2}{s}+(t-1)\binom t{s-1} = f_{2,s}(n,n)$.

    Now suppose that $V(G_t) \neq \emptyset$.
    Since every vertex in $G_t$ has degree at least $t+1$, by Claim \ref{clm: base case sum of degree of nonedge}, $G_t$ is complete.
    By Claim \ref{clm: base case no clique of order n-1}, we have 
    \begin{equation*}
        |V(G_t)| \leq n - 2.
    \end{equation*}
    Let $t' = n + 1 - |V(G_t)|$.
    Then $3 \leq t' \leq t$.
    Delete vertices with degree at most $t'$ iteratively from $G$ and denote the resulting graph $H(G,t')$ by $G_{t'}$.
    Since $t' \leq t$, we have $G_t \subseteq G_{t'}$.

    \begin{claim}\label{clm: base case two subgraphs are same}
        $G_t = G_{t'}$.
    \end{claim}
    \begin{proof}[Proof of Claim \ref{clm: base case two subgraphs are same}]
        Suppose to the contrary that there exists a vertex $u$ in $V(G_{t'}) \setminus V(G_t)$. Then $u$ has at most $t$ neighbors in $G_t$.
        Since $G_t$ is complete and has order at least $t+1$, there exists a vertex $v\in V(G_t)$ not adjacent to $u$. Since $u \in V(G_{t'})$ and $G_t$ is a complete graph, we have $d_G(u) \geq d_{G_{t'}}(u) \geq t' + 1$ and $d_G(v) \geq d_{G_t}(v) = |V(G_t)| - 1$.
        Then $d_G(u) + d_G(v) \geq t' + 1 + |V(G_t)| - 1 = n + 1$, a contradiction.
        Thus $G_t = G_{t'}$.
    \end{proof}

    Now we count the number of copies of $K_s$ in $G$.  By Claim~\ref{clm: base case two subgraphs are same}, the $t'$-disintegration of $G$ deletes exactly $n-|V(G_t)|=t'-1$ vertices and leaves the clique $V(G_t)$ of size $n+1-t'$. 
    Thus the total number of copies of $K_s$ in $G$ is at most
    \begin{equation*}
       N_s(G)\leq (t' - 1) \binom{t'}{s-1} + \binom{n + 1 - t'}{s}.
    \end{equation*}
    Let $g(a)=(a-1)\binom{a}{s-1} + \binom{n + 1 - a}{s}$. For $3\le a\le t$, a direct computation gives
    \[
    g(a+2)-2g(a+1)+g(a)
 =2\binom{a}{s-2}+(a+1)\binom{a}{s-3}+\binom{n-1-a}{s-2}\ge0,
    \]
  so $g$ is convex on the integer interval $[3,t]$. Since $3\le t'\le t$,
\[
 N_s(G)\le\max\{g(3),g(t)\}
 =\max\{f_{3,s}(n,n),f_{2,s}(n,n)\}\le f_s(n,n).
\]
This completes the base case.  
    
Now suppose that $n > k$, and that the theorem holds for all orders
between $k$ and $n-1$. Let $G$ be a $2$-connected graph of order $n$
with $|F_G(k)|\ge2$. We need to show that $N_s(G)\le f_s(n,k)$. 

    \begin{claim}\label{clm: induction step two-vertex cut adjacent}
        If $G$ has a two-vertex cut $\{u, v\}$ with $uv \in E(G)$, then $N_s(G) \leq f_s(n, k)$.
    \end{claim}
    \begin{proof}[Proof of Claim \ref{clm: induction step two-vertex cut adjacent}]

        Let $\{u, v\}$ be a two-vertex cut with $uv \in E(G)$, let $W_1, W_2, \dots, W_l$ be the components of $G-\{u, v\}$, where $l\geq 2$, and let $B_i=G[V(W_i)\cup \{u,v\}]$. Then $B_i$ is $2$-connected for each $i\in [l]$. Indeed, if there exists a cut vertex $x$ in $B_i$, then there exists a component of $B_i$ connected only by $x$, and then $x$ is a cut vertex in $G$, a contradiction.

        We show that some $B_i$ contains two bad edges. 
        If $uv\in F_G(k)$, then choose a component $W_i$ which contains a bad edge and $B_i$ contains two bad edges.
        If $uv\notin F_G(k)$, then there exists a cycle of length at least $k$ containing $uv$ and this cycle lies in a $B_i$.
        For each edge $e\in E(B_j) \setminus \{uv\}$, where $i \neq j$, there exists a cycle containing $uv$ and $e$ since $B_j$ is $2$-connected.
        Combining these two cycles and deleting $uv$, we obtain a cycle containing $e$ of length at least $k+1>k$.
        Thus all bad edges are in $B_i$.
        
        Without loss of generality, we may assume that $B_1$ contains at least two bad edges. Let $R = G - W_1$, $n_1 = |V(B_1)|$, and $n_2= |V(R)|$. Then $B_1,R$ are $2$-connected. Since there is no edge between $W_1$ and $G[V(R)\setminus\{u,v\}]$, every clique of size at least three only lies in $B_1$ or in $R$,  and thus
        \begin{equation*}
         N_s(G) = N_s(B_1) + N_s(R).
        \end{equation*}
        Choose $e_1 \in (F_G(k) \cap E(B_1)) \setminus \{uv\}$ with the maximum $c_{e_1, uv}(B_1)$. Since $B_1$ is $2$-connected, by Observation~\ref{lem:two-edges-cycle}, $c_{e_1, uv}(B_1) \geq 3$. Combining a longest cycle of $B_1$ containing $e_1$ and $uv$ with a longest cycle of $R$ containing $uv$, and deleting $uv$, we obtain
        \begin{equation}\label{eq: induction step ce1G}
         c_{e_1, uv}(B_1) + c_{uv}(R) - 2 \leq c_{e_1}(G) \leq k-1.
        \end{equation}
        
        \noindent
        \textbf{Case 1. } $c_{e_1, uv}(B_1) = 3$.
        
        Without loss of generality, we may assume that $e_1 = uw$, and then $vw$ is an edge. By \eqref{eq: induction step ce1G}, $c_{uv}(R) \leq k - 2$.
       According to Theorem \ref{thm:one-bad}, we have
        \begin{equation*}
            N_s(R) \leq q_2 \binom{k-2}{s} + \binom{r_2 + 2}{s}, \; n_2 - 2 = q_2 (k-4) + r_2, \; 0 \leq r_2 < k-4.
        \end{equation*}

        \noindent
        \textbf{Case 1.1 } $n_1 = 3$.
        
        Then $B_1$ is a triangle $uvwu$, and $N_s(B_1) = \binom{3}{s}$.
        Since $n=n_1+n_2-2$, we have $n_2-2=n-3$; and hence $q_2=q$ and $r_2=r$.
        \begin{equation*}
            N_s(G)=N_s(B_1)+N_s(R)\le q\binom{k-2}{s}+\binom{r+2}{s}+\binom{3}{s}=f_{1,s}(n,k).
        \end{equation*}

        \noindent
        \textbf{Case 1.2} $n_1 \geq 4$.

        We first claim that $N_{B_1}(v)=\{u,w\}$.
        Suppose there exists a $x \in N_{B_1}(v) \setminus \{u, w\}$ in $W_1$.
        Since $W_1$ is connected, there exists a path with endvertices $w$ and $x$.
        This path together with $w u v x$ form a cycle of length at least four containing $uv$ and $e_1$ in $B_1$, a contradiction.
        Thus the number of copies of $K_s$ containing $v$ is at most $\binom{2}{s-1}$.

        We claim that $J= G[V(B_1)\setminus\{v\}]$ is $2$-connected.
        Since $B_1$ is $2$-connected, $B_1 - z$ is connected for every $z \in V(J)$.
        If $z \notin \{u, w\}$, then deleting $v$ preserves connectivity.
        If $z \in \{u, w\}$, then $v$ is a leaf of $B_1 - z$ and deleting it preserves connectivity.
        Thus $J- z$ is connected for every $z \in V(J)$ and $J$ is $2$-connected.

        We next show that $uv$ is a bad edge. For each edge $e \in E(J) \setminus \{uw\}$, since $J$ is $2$-connected, there exists a cycle containing $e$ and $uw$ by Observation~\ref{lem:two-edges-cycle}.
        Replacing $uw$ by $u v w$, we obtain a cycle of length at least four containing $e$ and $uv$ in $B_1$.
        For edge $vw$, choose a cycle containing $uw$ in $J$ and replace $uw$ by $u v w$, we obtain a cycle of length at least four containing $vw$ and $uv$ in $B_1$. Thus every edge of $B_1$ other than $uw$ and $uv$ lies on a cycle of length at least four together with $uv$. By the choice of $e_1$, we have
        $F_G(k) \cap E(B_1) \subseteq \{uw, uv\}$. Thus $uv\in F_G(k)$. Therefore, we have $c_{uw}(B_1 - v) \leq k - 2$, otherwise we can find a cycle of length at least $k$ containing $uv$.
        Thus by Theorem \ref{thm:one-bad}, we have
        \begin{equation*}
            N_s(J) \leq q_1 \binom{k-2}{s} + \binom{r_1 + 2}{s}, \; n_1 - 3 = q_1 (k-4) + r_1, \; 0 \leq r_1 < k-4.
        \end{equation*}
        Consequently,
        \begin{align*}
            N_s(G) &= N_s(J)+\binom{2}{s-1}+N_s(R)\\
            &\leq q_1 \binom{k-2}{s} + \binom{r_1 + 2}{s} + \binom{2}{s-1} + q_2 \binom{k-2}{s} + \binom{r_2 + 2}{s} \leq f_{1, s}(n, k),
        \end{align*}
        where the last inequality follows from Lemma \ref{lem:packing} with $M=k-4$ since $n - 3 = (q_1 + q_2)(k-4) + r_1 + r_2$ and $\binom{2}{s-1} \leq \binom{3}{s}$ for $s \geq 3$.

        \noindent
        \textbf{Case 2. } $c_{e_1, uv}(B_1) \geq 4$.

        By \eqref{eq: induction step ce1G}, we have $c_{uv}(R) \leq k - 3$ in this case. According to Theorem~\ref{thm:one-bad}, we have
        \begin{equation*}
            N_s(R) \leq q_2 \binom{k-3}{s} + \binom{r_2 + 2}{s}, \; n_2 - 2 = q_2 (k-5) + r_2, \; 0 \leq r_2 < k-5.
        \end{equation*}

        \noindent
        \textbf{Case 2.1 } $n_1 \geq k$.
        
        Since $n_2\ge3$, we have $k\le n_1<n$. By the induction hypothesis, we have $ N_s(B_1) \leq f_s(n_1, k)$. Therefore, 
        \begin{equation*}
          N_s(G) = N_s(B_1) + N_s(R) \leq f_s(n_1, k) + q_2 \binom{k-3}{s} + \binom{r_2 + 2}{s} \leq f_s(n, k),
        \end{equation*}
        where the last inequality follows from Lemma \ref{lem:lem34}.

        \noindent
        \textbf{Case 2.2} $n_1 = k - 1$.
        
In this subcase, we have $n-3=(k-4)+(n_2-2)$. If $e(B_1) \leq \binom{k - 2}{2} + 2$, then by Theorem \ref{thm:KK}, we have
        \begin{equation*}
            N_s(B_1) \leq \binom{k-2}{s} + \binom{2}{s-1}.
        \end{equation*}
        Hence,
        \begin{equation*}
            N_s(G) \leq \binom{k-2}{s} + \binom{2}{s-1} + q_2 \binom{k-3}{s} + \binom{r_2 + 2}{s} \leq f_{1, s}(n, k),
        \end{equation*}
        where the last inequality follows from Lemma \ref{lem:packing} with $M = k-4$ since $n-3 = (k-4)+q_2(k-5)+r_2$ and $\binom{2}{s-1} = \binom{3}{s}$ for $s \geq 3$.

        If $e(B_1) = \binom{k-2}{2} + 3$, then Theorem~\ref{thm:dense-two-edges}\,(ii) gives $c_{e_1, uv}(B_1) \geq k-2$.
        Thus we have $c_{uv}(R) \leq 3$.
        By Theorem \ref{thm:one-bad}, we have $N_s(R) \leq (n_2 - 2) \binom{3}{s}$.
        Moreover, according to Theorem \ref{thm:KK}, we have $N_s(B_1) \leq \binom{k-2}{s} + \binom{3}{s-1}$. Hence, we have
        \begin{equation*}
            N_s(G) \leq \binom{k-2}{s} + \binom{3}{s-1} + (n_2 - 2) \binom{3}{s} \leq f_{3, s}(n, k).
        \end{equation*}

        If $e(B_1) > \binom{k-2}{2} + 3$, then Theorem~\ref{thm:dense-two-edges}\,(i) gives $c_{e_1,uv}(B_1)=k-1$. Since $c_{uv}(R) \geq 3$, we have $c_{e_1}(G) \geq k$, a contradiction.

\medskip
        \noindent
        \textbf{Case 2.3 } $4 \leq n_1 \leq k-2$.

        Suppose first that $e(B_1) \leq \binom{n_1 - 1}{2} + 3$, then by Theorem \ref{thm:KK}, we have $N_s(B_1) \leq \binom{n_1 - 1}{s} + \binom{3}{s-1}$.
        Thus we have
        \begin{equation*}
           N_s(G) \leq \binom{n_1 - 1}{s} + \binom{3}{s-1} + q_2 \binom{k-3}{s} + \binom{r_2 + 2}{s} \leq f_{1, s}(n, k),
        \end{equation*}
        where the last inequality follows from Lemma \ref{lem:lem35}.

        Now, suppose that $e(B_1) > \binom{n_1 - 1}{2} + 3$. By
Theorem~\ref{thm:dense-two-edges}\,(i), $c_{e_1,uv}(B_1)=n_1$. By \eqref{eq: induction step ce1G}, we have $c_{uv}(R) \leq k - n_1 + 1$.
        According to Theorem \ref{thm:one-bad}, we have $N_s(R) \leq q_2 \binom{k - n_1 + 1}{s} + \binom{r_2 + 2}{s}$, where $n_2 - 2 = q_2(k - n_1 - 1) + r_2, 0 \leq r_2 < k - n_1 - 1$.
        Since $n > k$, we have $n_2 - 2 = n - n_1 \geq k+1-n_1$, so $q_2 \geq 1$.
        Since $1 \leq k-n_1-1 \leq k-4$, $n_1 -2 \leq k-4$ and $(n_1-2)+(k-n_1-1) = (k-4) + 1$, by Lemma \ref{lem:packing} with $M = k-4$ we have $\binom{n_1}{s}+\binom{k-n_1+1}{s} \leq \binom{k-2}{s}+\binom{3}{s}$.
        Since $(k-4)+(q_2-1)(k-n_1-1)+r_2 = n-3= q(k-4)+r$ where $0 \leq r < k-4$, by Lemma \ref{lem:packing} with $M= k-4$ we have
        \begin{align*}
            N_s(G) \leq& \binom{n_1}{s} + q_2 \binom{k - n_1 + 1}{s} + \binom{r_2 + 2}{s} \\
            \leq& \binom{3}{s} + \binom{k-2}{s} +(q_2-1)\binom{k-n_1+1}{s} + \binom{r_2+2}{s} \\
            \leq & \binom{3}{s} +  q \binom{k-2}{s}+\binom{r+2}{s}
            = f_{1,s}(n,k).
        \end{align*}
        This completes the proof of Claim~\ref{clm: induction step two-vertex cut adjacent}.
    \end{proof}

    \begin{claim}\label{clm: inductive step no adjacent two-vertex cut}
        Assume that $G$ has no adjacent two-vertex cut, and let $e_1, e_2 \in F_G(k)$. If there exists an edge $uv \notin \{e_1, e_2\}$ with $N_G(u) \cap N_G(v) = \emptyset$, then $N_s(G) \leq f_s(n, k)$.
    \end{claim}
    \begin{proof}[Proof of Claim \ref{clm: inductive step no adjacent two-vertex cut}]
Since $G$ has no adjacent two-vertex cut, $G- \{u, v\}$ is connected. By Lemma \ref{lem:contraction}, $G / uv$ is $2$-connected and $N_s(G / uv) \geq N_s(G)$. Since $u$ and $v$
have no common neighbour and $uv\notin\{e_1,e_2\}$, the edges $e_1$
and $e_2$ remain distinct in $G/ uv$.
We claim that $c_{e_i}(G/ uv)\le c_{e_i}(G)<k$ for $i=1,2$. 
Indeed, take a cycle $C$ of $G/uv$ containing $e_i$.  
Let $w$ be the vertex obtained by contracting $u$ and $v$.
If $w\notin V(C)$, it is already the required cycle in $G$. 
Otherwise let $a,b$ be the two neighbours of $w$ on $C$.  
Each of $a,b$ is adjacent to exactly one of $u,v$.  
If $a$ and $b$ are both adjacent to the same vertex, say $u$, then replace $w$ by $u$.  
If $a$ and $b$ are adjacent to different vertices among $u$ and $v$, replace the segment $awb$ by $auvb$ or $avub$.  
The resulting cycle in $G$ contains $e_i$ and has at least $|V(C)|$ vertices.
Hence $|F_{G/uv}(k)|\ge2$.
Since $|V(G/uv)|=n-1\ge k$, by the induction hypothesis, we have
\[
 N_s(G)\le N_s(G/uv)\le f_s(n-1,k)\le f_s(n,k).
\]\end{proof}

    Now assume for contradiction that $n > k$ and there exists a $2$-connected graph of order $n$ with $|F_G(k)| \geq 2$ and $N_s(G) > f_s(n, k)$. Let $G$ be such a graph satisfying:
    \begin{enumerate}
        \item[(1)] $G$ has the maximum number of copies of $K_s$, and
        \item[(2)] subject to (1), $\lambda(G)$ is minimum,
    \end{enumerate}
    where $\lambda(G)$ denotes the minimum length of a cycle of $G$
containing two distinct bad edges; such a cycle exists by
Observation~\ref{lem:two-edges-cycle}.  By Claim~\ref{clm: induction step two-vertex cut adjacent}, $G$ has no adjacent two-vertex cut.

    \begin{claim}\label{clm: inductive step minimum cycle length 3}
        $\lambda(G) = 3$.
    \end{claim}
    \begin{proof}[Proof of Claim \ref{clm: inductive step minimum cycle length 3}]
        Suppose that $\lambda(G)\ge4$, and let $C$ be a cycle of length
$\lambda(G)$ containing two distinct bad edges $e_1$ and $e_2$.
        Choose an edge $uv \notin \{e_1, e_2\}$ in $C$.
        By Claim \ref{clm: inductive step no adjacent two-vertex cut}, we may assume that $N_G(u) \cap N_G(v) \neq \emptyset$.
        Apply edge switching to $uv$ and denote the resulting graph by $G' = G[v \to u]$.
        By Lemmas~\ref{lem:switch-connectivity} and \ref{lem:switch-cliques}, $G'$ is $2$-connected and $N_s(G') \geq N_s(G)$ and thus $G'$ has the maximum number of copies of $K_s$.
         
        If $v$ is incident to neither $e_1$ nor $e_2$, then by Lemma \ref{lem:switch-cycles}\, (i), (iii), $e_1$ and $e_2$ are in $F_{G'}(k)$ and $|F_{G'}(k)| \geq 2$.
        Let $w$ be the other neighbor of $v$ on $C$. By
Lemma~\ref{lem:switch-cycles}\,(ii), $uw\in E(G')$.
        Moreover, every edge of $C$ not incident with $v$ is still an edge of $G'$, so $C'=C-v+uw$ is a cycle of length $|C|-1$.
        
       If $v$ is incident to one of $e_1$ and $e_2$, say $e_1=vw$, then
$e_2$ is bad in $G'$ as above, and the edge $uw$ is bad in $G'$ by
Lemma~\ref{lem:switch-cycles}\,(ii), since
$c_{uw}(G')\le c_{vw}(G)\le k-1$. The edges $uw$ and $e_2$ are
distinct, since $e_2\in E(C)$ but $uw\notin E(C)$ as $|C|\ge4$, and
$C'$ contains both of them.

In both cases, $G'$ satisfies (1) and $\lambda(G')\le|C|-1<\lambda(G)$,
a contradiction. 
    \end{proof}

By Claim~\ref{clm: inductive step minimum cycle length 3}, two bad edges of $G$ lie on a triangle. Among all graphs $G$ satisfying (1)
and (2), and all triangles $uv_1v_2$ of $G$ with $uv_1,uv_2\in F_G(k)$,
choose one with $d_G(u)$ maximum.

    \begin{claim}\label{clm: inductive step universal vertex}
        $d_G(u)=n-1$.
    \end{claim}
    \begin{proof}[Proof of Claim \ref{clm: inductive step universal vertex}]
        Suppose that $w$ is not adjacent to $u$.
        By Claim \ref{clm: induction step two-vertex cut adjacent}, we may assume that $v_1 v_2$ is not a two-vertex cut.
        Then $G - \{v_1, v_2\}$ is connected and there exists a path connecting $u$ and $w$.
        Choose a shortest path connecting $u$ and $w$ and let $u, x$ and $y$ be the first three vertices.
        Since $uy$ is a nonedge, $N_G(x) \setminus N_G[u] \neq \emptyset$.
        By Claims~\ref{clm: induction step two-vertex cut adjacent} and \ref{clm: inductive step no adjacent two-vertex cut}, we may assume that $ux$ is not a two-vertex cut and $N_G(u) \cap N_G(x) \neq \emptyset$.
        By Lemmas~\ref{lem:switch-connectivity} and \ref{lem:switch-cliques}, the graph $G[x \to u]$ is $2$-connected and has the maximum number of copies of $K_s$.
        By Lemma \ref{lem:switch-cycles}\, (i), $u v_1, u v_2 \in F_{G[x \to u]}(k)$ and the minimum length of cycle containing two edges of $F_{G[x \to u]}(k)$ is three.
        But $d_{G[x \to u]}(u) > d_G(u)$, a contradiction.
    \end{proof}

    Let $Q = G - u$. If $Q$ is not $2$-connected, then $u$ together with a cut vertex form an adjacent two-vertex cut and we are done.
    So suppose that $Q$ is $2$-connected.

    \begin{claim}\label{clm: indcutive step small circumference G'}
        $Q$ has no cycle of length at least $k-1$.
    \end{claim}
    \begin{proof}[Proof of Claim \ref{clm: indcutive step small circumference G'}]
        Suppose that $C$ is a cycle of $Q$ with length at least $k-1$. If
$v_1\in V(C)$, let $x$ be a neighbour of $v_1$ on $C$; then
$C-v_1x$ together with $xu$ and $uv_1$ is a cycle of length at least
$k$ containing $uv_1$. We may assume that $v_1\notin V(C)$, let $P$ be a shortest path in $Q$ from $v_1$ to $V(C)$, let $x$ be its end vertex on $C$, and let $x'$
be a neighbour of $x$ on $C$; then $uv_1Px\overrightarrow C[x,x']x'u$ is a
cycle of length at least $k+1$ containing $uv_1$, where $ \overrightarrow C[x,x']$ is path obtained by deleting edge $x x'$ from $C$. Both contradict
$uv_1\in F_G(k)$.
    \end{proof}
\medskip

    Since $u$ is adjacent to all other vertices, every copy of $K_s$ either avoids $u$ or consists of $u$ and an $(s-1)$-clique of $Q$. Thus, by Corollary \ref{cor:weighted-luo} we have
    \begin{equation*}
        N_s(G) = N_{s-1}(Q) + N_s(Q) \leq \max \{f_{2, s}(n, k), f_{3, s}(n, k)\} \leq f_s(n, k), 
    \end{equation*}
    contradicting to $N_s(G) > f_s(n, k)$.
    This completes the proof.
\end{proof}

\textbf{Acknowledgement}:
The research of Cheng is partially supported by the National Natural Science Foundation of China (Nos. 12131013 and 12471334), and the China Scholarship Council (No. 202406290241).

The research of Gy\H{o}ri is partially supported by the National Research, Development and Innovation Office NKFIH (grant K132696).

The research of Zhang is partially supported by the China Scholarship Council (No. 202606140098).

\section{Appendix}

In this section, we give the proof of Corollary \ref{cor:high-cliques} and the necessary calculation.

\begin{lemma}\label{lem:forcoro}
    For all integers $n \geq k \geq 6$ and $s \geq 5$, 
    \begin{equation*}
        f_{2,s}(n,k) \leq f_{1,s}(n,k) \text{ and } f_{3,s}(n,k) \leq f_{1,s}(n,k).
    \end{equation*}
\end{lemma}

\begin{proof}
    We compare $f_{1,s}(n,k)$ with $f_{2,s}(n,k)$ and $f_{3,s}(n,k)$.
    Since $s\ge5$ and $n-3\ge k-3$, we have
\[
 f_{3,s}(n,k)=\binom{k-2}{s}\le f_{1,s}(n,k).
\]
It remains to compare $f_{2,s}(n, k)$ with $f_{1,s}(n, k)$.
First we show that,
\begin{equation}\label{eq:main-binomial}
 \binom{k-2}{s}\ge(k-3)\binom t{s-1}
                     +(k-2t)\binom t{s-2}.
\end{equation}
For $k=2t$.
If $\binom t{s-1}=0$, then we are done.
Otherwise $t\ge4$ and $5\le s\le t+1$.  At $s=5$,
\[
 \frac{\binom{2t-2}{5}}{\binom t4}
 =\frac{8(2t-3)(2t-5)}{5t}\ge2t-3.
\]
Let $f(x) = \binom{2t-2}{x} / \binom{t}{x-1}$ be a function on $x \in [5, t]$.
Then $f(x+1) / f(x) = \frac{x(2t-2-x)}{(x+1)(t-x+1)}\ge1$.
Thus $f(x)$ is nondecreasing.
This proves \eqref{eq:main-binomial} for even $k$.

For $k=2t+1$. 
Using the even case and Pascal's rule, we have
\begin{align*}
 \binom{2t-1}{s} = \binom{2t-2}{s} + \binom{2t-2}{s-1}
 \ge(2t-3)\binom t{s-1}+\binom{2t-2}{s-1}
 \ge(2t-2)\binom t{s-1}+\binom t{s-2},
\end{align*}
since $2t-2\ge t+1$ for $t\ge3$.
This proves \eqref{eq:main-binomial} for odd $k$.

Let $g(x) = \binom{x+2}{s} - x \binom{t}{s-1}$.
Then $g(x+1) - g(x) = \binom{x+2}{s-1} - \binom{t}{s-1}$ which is nonpositive for $0 \leq x \leq t-2$ and nonnegative for $x \geq t-2$.
Thus $g(x) \geq g(t-2)$ for $x \geq 0$ and we have
\begin{equation}\label{eq:residual}
\binom{r+2}{s}-r\binom{t}{s-1}
\ge
\binom{t}{s}-(t-2)\binom{t}{s-1}.
\end{equation}

By Pascal's rule, we have
\[
f_{2,s}(n,k)
=\binom{t}{s}+(n-t)\binom{t}{s-1}
+(k-2t)\binom{t}{s-2}.
\]
Since $n\ge k$ and $n-3=q(k-4)+r$, we have
\[
\begin{aligned}
&f_{1,s}(n,k)-f_{2,s}(n,k)\\
=&q\left(\binom{k-2}{s}
  -(k-4)\binom{t}{s-1}\right)
 +\binom{r+2}{s}-r\binom{t}{s-1}\\
&-\binom{t}{s}
 -(3-t)\binom{t}{s-1}
 -(k-2t)\binom{t}{s-2}\\
\ge& q\left(\binom{k-2}{s}
  -(k-4)\binom{t}{s-1}\right)
 -\binom{t}{s-1}
 -(k-2t)\binom{t}{s-2}\\
\ge&(q-1)\left(
  \binom{t}{s-1}
  +(k-2t)\binom{t}{s-2}
  \right)\ge0,
\end{aligned}
\]
the first inequality follows form \ref{eq:residual} and the second inequality follows from \ref{eq:main-binomial}.
Thus $f_{2,s}(n,k)\le f_{1,s}(n,k)$.

\end{proof}

\begin{proof}[Proof of Corollary \ref{cor:high-cliques}]
    By Theorem \ref{thm:main} and Lemma \ref{lem:forcoro}, the statement holds for $s \geq 5$.
\end{proof}

We will use the following Lemma.

\begin{lemma}\label{lem:packing}
Let $s \geq 3$, $M\ge1$, and $0\le a_i\le M$ be integers with
$\sum_i a_i=QM+R$, where $0\le R<M$.  Then
\begin{equation}\label{eq:packing}
 \sum_i\binom{a_i+2}{s}
 \le Q\binom{M+2}{s}+\binom{R+2}{s}.
\end{equation}
The bound is attained by $Q$ parts of size $M$ and one part of
size $R$.  In addition, for $0\le j\le M$,
\begin{equation}\label{eq:linear}
 \binom{j+2}{s}\le\frac{j}{M}\binom{M+2}{s}.
\end{equation}
\end{lemma}
\begin{proof}
Let $f(j) = \binom{j+2}{s}$ be a function on $j \geq 0$.
Since $f(j+1) - f(j) = \binom{j+2}{s-1} \geq 0$, we have
\begin{equation*}
    f(a-1) + f(b+1) - (f(a) +f(b)) = \binom{b+2}{s-1} - \binom{a+1}{s-1} \geq 0
\end{equation*}
for $0 < a \leq b < M$.
Repeating this operation leaves $Q$ parts of size $M$ and
at most one part $R$.  
This proves \eqref{eq:packing}.
By a direct calculation, the \eqref{eq:linear} holds.
\end{proof}

\begin{lemma}\label{lem:comparison}
Let $s \geq 3$.
For every $n\ge k\ge6$:
\begin{enumerate}
\item[(i)] Either $f_{2,s}(n,k)\le f_{1,s}(n,k)$ for all $n\ge k$,
      or
      \begin{equation}\label{eq:slope}
       A\binom{k-3}{s}+\binom{B+2}{s}
          \le y\binom{\lfloor k/2\rfloor}{s-1},
      \end{equation}
      where $y=A(k-5)+B$ with $0\le B<k-5$.
\item[(ii)] One has $f_{3,s}(n,k)\le\max\{f_{1,s}(n,k),f_{2,s}(n,k)\}$
      except 
      \begin{itemize}
          \item when $s=3$, $k\ge9$ and $n\in\{k,k+1,k+2\}$, or
          \item when $s=4$, $k\ge9$ and $n\in\{k,k+1\}$.
      \end{itemize}
\end{enumerate}
\end{lemma}

\begin{proof}
We first prove statement (i).
Let $g_1(r) = \binom{r+2}{s} - r \binom{t}{s-1}$, where $s \in \{3, 4\}$.
Then $g_1(r+1) - g_1(r) = \binom{r+2}{s-1} - \binom{t}{s-1}$ which is nonpositive for $0 \leq r \leq t-2$ and nonnegative for $r \geq t-2$.
Thus $g_1(r) \geq g_1(t-2) = \binom{t}{s}-(t-2)\binom{t}{s-1}$ for $r \geq 0$.
Let $n-3=q(k-4)+r$, we have
\begin{equation}\label{eq:comparison-bound}
\begin{aligned}
&f_{1,s}(n,k)-f_{2,s}(n,k)\\
=&q\left(\binom{k-2}{s}
  -(k-4)\binom{t}{s-1}\right)
 +\binom{r+2}{s}-r\binom{t}{s-1} + \binom{3}{s}\\
&-\binom{t}{s}
 -(3-t)\binom{t}{s-1}
 -(k-2t)\binom{t}{s-2}\\
\ge& q\left(\binom{k-2}{s}
  -(k-4)\binom{t}{s-1}\right)
 -\binom{t}{s-1}
 -(k-2t)\binom{t}{s-2} + \binom{3}{s}\\
=&(q-1)\left(
\binom{k-2}{s}-(k-4)\binom{t}{s-1}
\right)\\
&+\binom{k-2}{s}-(k-3)\binom{t}{s-1}
+\binom{3}{s}-(k-2t)\binom{t}{s-2}.
\end{aligned}
\end{equation}

Let $\Delta=\binom{k-2}{s}-(k-3)\binom{t}{s-1}
+\binom{3}{s}-(k-2t)\binom{t}{s-2}$.
For $s\ge5$, the statement (i) follows from Lemma 
\ref{lem:forcoro}. 
So we may assume that $s=3,4$. Observe that
\[
\begin{aligned}
\binom{k-2}{s}-(k-4)\binom{t}{s-1}=\Delta+\binom{t}{s-1}-\binom{3}{s}
+(k-2t)\binom{t}{s-2}
\ge\Delta,
\end{aligned}
\]
where the last inequality follows from
$\binom{t}{s-1}\ge\binom{3}{s}$.
So if $\Delta\ge0$, then \eqref{eq:comparison-bound} and $f_{2,s}(n,k)\le f_{1,s}(n,k)$ for all $n\ge k$.

A direct calculation gives
\[
\Delta=
\begin{cases}
\displaystyle
1+\frac{(2t-3)(t-1)(t-8)}{6},
&s=3,\ k=2t,\\[2mm]
\displaystyle
\frac{t(t-1)(t-5)}{3},
&s=3,\ k=2t+1,\\[2mm]
\displaystyle
\frac{(t-1)(t-2)(2t-3)(t-5)}{6},
&s=4,\ k=2t,\\[2mm]
\displaystyle
\frac{(t-1)\bigl(t(t-2)(t-3)-3\bigr)}{3},
&s=4,\ k=2t+1.
\end{cases}
\]
The $\Delta$ is nonnegative for $s=3$ when $k \geq 16$ is even or $k \geq 11$ is odd, and for $s = 4$ when $k \geq 10$ is even or $k \geq 9$ is odd.
Thus $f_{2,s}(n,k)\le f_{1,s}(n,k)$.

For the remaining cases, let $y=A(k-5)+B$, where $0\le B<k-5$.
By \eqref{eq:linear}, we have
\begin{equation*}
    A\binom{k-3}{s}+\binom{B+2}{s}\le\left(A+\frac{B}{k-5}\right)
\binom{k-3}{s}=\frac{y}{k-5}\binom{k-3}{s}.
\end{equation*}
By a direct calculation, we have
\begin{equation*}
\frac{1}{k-5}\binom{k-3}{s}
\le\binom{t}{s-1}
\end{equation*}
when $s=3$ and $k\in\{6,7,8,9,10,12,14\}$ or $s=4$ and $k\in\{6,7,8\}$.
This proves statement (i).

We now prove (ii). If $s\ge5$, then
$f_{3,s}(n,k)=\binom{k-2}{s}
\le f_{1,s}(n,k)$.
For $s=3,4$ and $k=6,7,8$, a direct calculation shows that
$f_{3,s}(n,k)\leq f_{2,s}(n,k)$.

It remains to consider $s=3,4$ and $k\ge9$.
Let $n-3=q(k-4)+r$, where $0\le r<k-4$.
By the definitions of $f_{1,s}$ and $f_{3,s}$, we have
\begin{align*}
f_{1,s}(n,k)-f_{3,s}(n,k)
=(q-1)\left[
\binom{k-2}{s}-(k-4)\binom{3}{s-1}
\right]+\binom{r+2}{s}-(r+1)\binom{3}{s-1}
+\binom{3}{s}.
\end{align*}

Let $g_2(k) = \binom{k-2}{s}-(k-4)\binom{3}{s-1}$.
Then $g_2(k+1) - g_2(k) = \binom{k-2}{s-1}-\binom{3}{s-1}>0$.
Thus for $k\ge9$, we have $g_2(k) \geq 20$ when $s = 3$ and $g_2(k) \geq 30$ when $s = 4$.

Let $g_3(r) = \binom{r+2}{s}-(r+1)\binom{3}{s-1}
+\binom{3}{s}$.
By a direct calculation, we have $g_3(r) \geq -4$ when $s = 3$ and $g_3(r) \geq -2$ when $s = 4$.
If $q\ge2$, then we have $f_{1,s}(n,k)-f_{3,s}(n,k) \geq 20(q-1)-4$ when $s = 3$ and $f_{1,s}(n,k)-f_{3,s}(n,k) \geq 30(q-1)-2$ when $s = 4$, which is positive.
If $q=1$, then $n\ge k$ implies $r\ge1$.
Since $g_3(r+1) - g_3(r) = \binom{r+2}{s-1} - \binom{3}{s-1} \geq 0$ for $r \geq 1$, a direct calculation gives $f_{1,s}(n,k)-f_{3,s}(n,k)$  be negative $s=3$ and $r\in\{1,2,3\}$ or $s=4$ and $r\in\{1,2\}$.
Since $n=k+r-1$, these correspond precisely
to the possible exceptions stated in statement (ii).
The proof is complete.
\end{proof}

\begin{lemma}\label{lem:lem34}
Let $s \geq 3$, $n_1\ge k\ge6$, $n_2\ge3$, and $n=n_1+n_2-2$.
Let $n_2-2=q_2(k-5)+r_2$, where $0\le r_2<k-5$.  
Then
\[
 f_s(n_1,k)+q_2\binom{k-3}{s}+\binom{r_2+2}{s}
 \le f_s(n,k).
\]
\end{lemma}

\begin{proof}
Let $n_1-3=q(k-4)+r$ where $0\le r<k-4$.
Applying \eqref{eq:packing}, we have
\begin{equation}\label{eq:absorb-one}
f_{1,s}(n_1,k)+q_2\binom{k-3}{s}+\binom{r_2+2}{s}
\le f_{1,s}(n,k).
\end{equation}

If $f_{2,s}(n_1,k)\le f_{1,s}(n_1,k)$,
the desired inequality follows from
\eqref{eq:absorb-one}. 
Otherwise, the statement (i) of Lemma
\ref{lem:comparison} gives
$
q_2\binom{k-3}{s}+\binom{r_2+2}{s}
\le (n_2-2)\binom{\lfloor k/2\rfloor}{s-1}.
$
Since
$
f_{2,s}(n,k)-f_{2,s}(n_1,k)
=(n_2-2)\binom{\lfloor k/2\rfloor}{s-1},
$
we have
\[
f_{2,s}(n_1,k)+q_2\binom{k-3}{s}+\binom{r_2+2}{s}
\le f_{2,s}(n,k).
\]

If
$
f_{3,s}(n_1,k)
\le\max\{f_{1,s}(n_1,k),f_{2,s}(n_1,k)\},
$
then we are done. 
Otherwise, by the statement (ii) of Lemma
\ref{lem:comparison}, we may assume that $k \geq 9, q = 1, n_1 = k + r - 1$, and $1 \leq r \leq 3$ when $s = 3$ or $1 \leq r \leq 2$ when $s = 4$.
In particular,
$
f_{3,s}(n_1,k)
=\binom{k-2}{s}+(r+1)\binom3{s-1}.
$

If $n_2=3$ or $4$, then $q_2=0$ and
$r_2=n_2-2\in\{1,2\}$. Since
$
\binom{r_2+2}{s}\le r_2\binom3{s-1},
$
we have
$
f_{3,s}(n_1,k)+\binom{r_2+2}{s}
\le f_{3,s}(n_1,k)+r_2\binom3{s-1}=f_{3,s}(n,k).
$

It remains to consider $n_2\ge5$.
We first show that
\begin{equation}\label{eq:exception-gain}
\begin{aligned}
f_{1,s}(n,k)\ge
\binom{k-2}{s}
+q_2\binom{k-3}{s}+\binom{r_2+2}{s}+\binom3s+\binom5{s-1}+\binom{r+1}{s}.
\end{aligned}
\end{equation}

Suppose that $q_2\ge1$. Since
\[
n-3=2(k-4)+(q_2-1)(k-5)+r_2+(r-1),
\]
by \eqref{eq:packing} we have
\[
\begin{aligned}
f_{1,s}(n,k)
\ge&
2\binom{k-2}{s}
+(q_2-1)\binom{k-3}{s}+\binom{r_2+2}{s}+\binom{r+1}{s}
+\binom3s\\
=&\binom{k-2}{s}
+q_2\binom{k-3}{s}+\binom{r_2+2}{s}+\binom{k-3}{s-1}+\binom{r+1}{s}
+\binom3s.
\end{aligned}
\]
As $k\ge9$, we obtain \eqref{eq:exception-gain} in this case.

Now suppose $q_2=0$. Then $r_2=n_2-2\ge3$.
Since $r_2<k-5$, we have $r_2+1\le k-4$.
Since 
$
n-3=(k-4)+(r_2+1)+(r-1),
$
by \eqref{eq:packing} we have
\[
\begin{aligned}
f_{1,s}(n,k)
&\ge \binom{k-2}{s}
+\binom{r_2+3}{s}+\binom{r+1}{s}+\binom3s\\
&=\binom{k-2}{s}+\binom{r_2+2}{s}
+\binom{r_2+2}{s-1}+\binom{r+1}{s}+\binom3s.
\end{aligned}
\]
Since $r_2\ge3$, we have
$\binom{r_2+2}{s-1}\ge\binom5{s-1}$.
Thus \eqref{eq:exception-gain} also holds in this case.

A direct calculation shows that
\begin{equation}\label{eq:exception-check}
\binom5{s-1}+\binom{r+1}{s}+\binom3s
\ge(r+1)\binom3{s-1}.
\end{equation}

Combining \eqref{eq:exception-gain} and
\eqref{eq:exception-check}, we have
\[
\begin{aligned}
f_{1,s}(n,k)
&\ge \binom{k-2}{s}
+(r+1)\binom3{s-1}
+q_2\binom{k-3}{s}+\binom{r_2+2}{s}\\
&=f_{3,s}(n_1,k)
+q_2\binom{k-3}{s}+\binom{r_2+2}{s}.
\end{aligned}
\]
This proof is completed.
\end{proof}

\begin{lemma}\label{lem:lem35}
Let $k\ge6$, $4\le n_1\le k-2$, and
$n_2\ge k-(n_1-3)-1$. 
Let $
n_2-2=q_2(k-5)+r_2$ with $0\le r_2<k-5,
$
and
$
n_1-3+n_2-2=q(k-4)+r$ with $0\le r<k-4.
$
Then for every $s\ge3$,
\[
\begin{aligned}
\binom{n_1-1}{s}+\binom3{s-1}
+q_2\binom{k-3}{s}+\binom{r_2+2}{s} \le
q\binom{k-2}{s}+\binom{r+2}{s}+\binom3s.
\end{aligned}
\]
\end{lemma}

\begin{proof}
We first show that
\begin{equation}\label{eq:lem35-gain}
\begin{aligned}
q\binom{k-2}{s}+\binom{r+2}{s}
-\binom{n_1-1}{s}
-q_2\binom{k-3}{s}-\binom{r_2+2}{s}
\ge\binom{k-4}{s-2}.
\end{aligned}
\end{equation}

Suppose first that $q_2\ge1$.
Since $n_1-3 + n_2 - 2 = (k-4) + (n_1-4) + (q_2-1)(k-5) + r_2$, by \eqref{eq:packing} we have
\[
\begin{aligned}
q\binom{k-2}{s}+\binom{r+2}{s}
\ge\binom{k-2}{s}+\binom{n_1-2}{s}+(q_2-1)\binom{k-3}{s}
+\binom{r_2+2}{s}.
\end{aligned}
\]
By Pascal's rule and $r\le k-5$,
\[
\begin{aligned}
\binom{k-2}{s}+\binom{n_1-2}{s}
-\binom{k-3}{s}-\binom{n_1-1}{s}=
\binom{k-3}{s-1}-\binom{n_1-2}{s-1}\ge
\binom{k-3}{s-1}-\binom{k-4}{s-1}
=\binom{k-4}{s-2}.
\end{aligned}
\]
Thus \eqref{eq:lem35-gain} holds when $q_2\ge1$.

Now suppose that $q_2=0$.
Since $n_2\ge k-(n_1-3)-1$, we have
$
k-3\le n_1-3+r_2\le2k-11.
$
Consequently, $q=1$ and $1\le r\le k-7$.
Since
$
n_1-3+r_2=(k-5)+(r+1)$ where
$0\le r+1<k-5.$
By \eqref{eq:packing} we have
\[
\binom{n_1-1}{s}+\binom{r_2+2}{s}
\le\binom{k-3}{s}+\binom{r+3}{s}.
\]
It follows that
\[
\begin{aligned}
&\binom{k-2}{s}+\binom{r+2}{s}
-\binom{n_1-1}{s}-\binom{r_2+2}{s}\\
\ge&
\binom{k-2}{s}+\binom{r+2}{s}
-\binom{k-3}{s}-\binom{r+3}{s}\\
=&
\binom{k-3}{s-1}-\binom{r+2}{s-1}\\
\ge&
\binom{k-3}{s-1}-\binom{k-4}{s-1}\\
=&\binom{k-4}{s-2},
\end{aligned}
\]
the second inequality uses $r+2\le k-5$.
Thus \eqref{eq:lem35-gain} holds when $q_2 = 0$.

Since $k\ge6$ and $s\ge3$, by a direct calculation, we have
$
\binom{k-4}{s-2}\ge
\binom3{s-1}-\binom3s.
$
Combining this inequality with
\eqref{eq:lem35-gain}, we finish the proof.
\end{proof}

\end{document}